\documentclass[11pt]{amsart}

\usepackage{amsmath,amssymb,amsthm,mathtools,mathrsfs,bm}
\usepackage{microtype}
\usepackage[colorlinks=true,linkcolor=blue,citecolor=blue,urlcolor=blue]{hyperref}
\usepackage{appendix}

\newtheorem{theorem}{Theorem}[section]
\newtheorem{proposition}[theorem]{Proposition}
\newtheorem{lemma}[theorem]{Lemma}
\newtheorem{corollary}[theorem]{Corollary}

\newtheorem{definition}[theorem]{Definition}
\theoremstyle{remark}
\newtheorem{remark}[theorem]{Remark}
\numberwithin{equation}{section}

\newcommand{\R}{\mathbb R}

\newcommand{\tr}{\operatorname{tr}}

\title[Sharp Reciprocal Sums of Minimal Immersions]
{Improvements of Classical Eigenvalue Inequalities II: Sharp Reciprocal Sums of Minimal Immersions}

\date{\today}

\author{Zuoqin Wang and Qingwei Zeng}
\thanks{Partially supported by NNSFC No. 12571064.} 

\address[Z. W.]{School of Mathematical Sciences\\
	University of Science and Technology of China\\
	Hefei, 230026\\ P.R. China} 
\email{wangzuoq@ustc.edu.cn}

\address[Q. Z.]{School of Mathematical Sciences\\
	University of Science and Technology of China\\
	Hefei, 230026\\ P.R. China} 
\email{qwzeng@mail.ustc.edu.cn}

\begin{document}
\begin{abstract}
We prove sharp reciprocal-sum inequalities for Laplace eigenvalues in conformal classes of closed manifolds admitting minimal immersions into spheres by first eigenfunctions. In dimension $n$, we show that the sum of the reciprocals of the first $n+1$ positive eigenvalues is bounded below by $(n+1)/n$ under volume-preserving conformal deformations. 
The major new ingredients of the proof are a monotonicity formula for a volume-Willmore energy  and a matrix comparison. 
We also establish a sharp inequality for the first four eigenvalues of the Clifford torus. However, the analogous full-cluster inequality fails for general minimal immersions, as demonstrated by an explicit counterexample on the Klein bottle. We further propose a weighted reciprocal sum and prove a conditional lower bound in the surface case.	
\end{abstract}

\maketitle

\section{Introduction}\label{sec:intro}

For any closed connected Riemannian manifold $(M, g)$, we denote by $\Delta_g$ the nonnegative Laplace-Beltrami operator and write its eigenvalues, counted with multiplicity, as
\begin{equation*}
      0=\lambda_0(M,g)<\lambda_1(M,g)\leq\lambda_2(M,g)\leq\cdots.
\end{equation*}
Now suppose $M$ admits an isometric minimal immersion into some sphere by
first eigenfunctions. The coordinate functions of such an immersion span a
distinguished subspace of the first eigenspace, which naturally suggests studying reciprocal sums over this entire first eigenvalue cluster rather than estimating individual eigenvalues.
The main purpose of this paper is to establish sharp lower
bounds for such reciprocal sums in the same conformal class. 

The study of eigenvalue inequalities on closed manifolds, together with the geometric techniques underlying them, goes back to Hersch's center-of-mass normalization \cite{Hersch} and the conformal-volume methods developed by Li-Yau \cite{LiYau} and El Soufi-Ilias \cite{ESI2}. 
More recently, matrix methods have proved effective in reciprocal-sum problems for Neumann eigenvalues. In particular, He-Li-Tang \cite{HeLiTang} confirm the Ashbaugh-Benguria conjecture by retaining the full first eigenspace. Further matrix inequalities were obtained in \cite{YouZhang,ChenYang}. Complementary results involving reciprocal sums on closed manifolds can be found in \cite{Eddaoudi,Chen}.

In Part I of this series \cite{WZ26}, we developed a matrix approach
to eigenvalue inequalities on the two-sphere, obtaining
quantitative estimates for the Hersch deficit and studying the
joint spectral range. The present paper continues this
matrix-based perspective in a different geometric setting. Instead of transplanting eigenfunctions from a model domain, we use the coordinate maps associated with the first eigenspace on closed manifolds. Two distinct mechanisms lead to our sharp inequalities: a coupled comparison between the mass and energy matrices for first-eigenfunction minimal immersions into spheres, and a uniform bound for the energy matrix of the M\"{o}bius-deformed Clifford torus.

\subsection{A sharp reciprocal-sum inequality}
Hersch \cite{Hersch} proved that every metric $g$ on $\mathbb{S}^2$ with area $4\pi$ satisfies
\begin{equation}\label{Her_inq}
      \frac{1}{\lambda_1(\mathbb{S}^2,g)}+\frac{1}{\lambda_2(\mathbb{S}^2,g)}+\frac{1}{\lambda_3(\mathbb{S}^2,g)}\geq\frac{3}{2}
\end{equation}
and the equality holds if and only if $g$ is isometric to the standard round metric $g_0$. Since $\lambda_1\leq\lambda_2\leq\lambda_3$, this immediately yields $\lambda_1(\mathbb{S}^2,g)\leq 2$. More generally, suppose $(M,g_0)$ admits an isometric minimal immersion into a sphere by first eigenfunctions. Li-Yau and El Soufi-Ilias \cite{LiYau,ESI2} showed that, for every metric $g\in[g_0]$ with the same volume, one has
\begin{equation}\label{es_inq}
      \lambda_1(M,g)\leq\lambda_1(M,g_0)=n.
\end{equation}
The major ingredient is the monotonicity of the volume along the M\"{o}bius orbit of a minimal immersion.  
Recently, by combining the volume monotonicity with the QR-decomposition technique which has been used, for example, in \cite{SCY08} and \cite{WX23}, Chen \cite{Chen} improved this inequality to 
\begin{equation}\label{Chen_inq}
      \frac{1}{\lambda_1(M,g)}+\cdots+\frac{1}{\lambda_{n}(M,g)}\geq 1.
\end{equation}

In this paper we first establish a new volume-Willmore energy monotonicity that is stronger than the volume monotonicity, using which we are able to obtain %a new sharp reciprocal-sum inequality. 
\iffalse 
It recovers Hersch's inequality \eqref{Her_inq} when $M=\mathbb S^2$, and provides a higher-dimensional extension in the setting of minimal immersions by first eigenfunctions. 
Moreover, it refines the classical Li-Yau-El Soufi-Ilias estimate \eqref{es_inq}, which controls only the first positive eigenvalue. It also contains the corresponding harmonic-mean estimate \eqref{Chen_inq} for the first $n$ eigenvalues, while providing additional information through the first $n+1$ eigenvalues.
\fi
%Our result can be viewed as 
a Hersch-type analogue of \eqref{es_inq}  in the setting of minimal immersions by first eigenfunctions. In particular, our inequality has \eqref{Her_inq} as a special case, and it enhances the inequalities \eqref{es_inq} and \eqref{Chen_inq}.

\begin{theorem}\label{main_theorem}
Let $(M^n,g_0),n\geq 2$ be a closed Riemannian manifold admitting an isometric minimal immersion to $\mathbb{S}^m$ by the first eigenfunctions. Then for any metric $g$ conformal to $g_0$ with the same volume,
      \begin{equation}\label{main_inequality} 
            \frac{1}{\lambda_1(M,g)}+\cdots+\frac{1}{\lambda_{n+1}(M,g)}\geq\frac{n+1}{n}.
      \end{equation}
      Moreover, if the image of the immersion is not a totally geodesic great $n$-sphere, then the equality holds if and only if $g=g_0$.
\end{theorem}
Our key geometric input is the following monotonicity formula for the volume-Willmore energy along the M\"{o}bius orbit of a minimal immersion, 
\begin{equation*}
      \frac{d}{dt}\mathcal{W}(\Phi_{tv}\circ u)\leq 0.
\end{equation*}
This monotonicity formula yields a uniform bound for the unweighted energy matrix and refines the volume-only comparison underlying the conformal-volume argument. Another ingredient is the concavity argument of the conformal factor raised to the power $\frac{n-2}{n}$, which couples the mass and energy matrices with a matrix inequality \eqref{KMC}.
\begin{remark}
	Given any conformal class $[g]$ on any closed $n$-manifold $M$, our proof actually yields 
      \begin{equation}\label{general_version}
            \frac{1}{\lambda_1(M,g)}+\cdots+\frac{1}{\lambda_{n+1}(M,g)}\geq\frac{n+1}{n}\left(\frac{\text{Vol}(M,g)}{\mathcal{W}_c(m,[g])}\right)^{2/n},
      \end{equation}
      where $m$ is an integer so that there exists a conformal immersion from $(M,[g])$ to $\mathbb{S}^m$, and $\mathcal{W}_c$ represents the conformal volume-Willmore energy 
      \begin{equation*}
            \mathcal{W}_c(m,[g]):=\inf_{\phi}\sup_{a\in\mathbb{B}^{m+1}}\mathcal{W}(\Phi_a\circ\phi),
      \end{equation*}
      where the infimum is taken over all conformal immersions $\phi$  from $(M,[g])$ to $\mathbb{S}^m$. Moreover, adjusting the proofs in \cite{Chen, LiYau} one can show that the equality in \eqref{general_version} holds if and only if, up to a scaling,  $(M, g)$ admits an isometric minimal immersion to $\mathbb{S}^m$ by first eigenfunctions. 
      %The present paper will not prove this result.
\end{remark}

Taking $(M,g_0)$ to be the standard sphere $\mathbb{S}^n$, whose eigenspace of $\lambda_1=n$ is spanned by the Euclidean coordinate functions $x_1,\cdots,x_{n+1}$, we obtain the following consequence.

\begin{corollary}\label{sphere_theorem}
Let $g$ be a metric on $\mathbb{S}^n$ conformal to the standard metric $g_0$ with the same volume. Then
      \begin{equation}\label{sphere_inequality} 
            \frac{1}{\lambda_1(\mathbb{S}^n,g)}+\cdots+\frac{1}{\lambda_{n+1}(\mathbb{S}^n,g)}\geq\frac{n+1}{n},
      \end{equation}
and the equality holds if and only if $g$ is isometric to $g_0$.
\end{corollary}

The same quantity on $\mathbb{S}^n$ was also considered in \cite[Theorem 1.2]{Eddaoudi}, where the estimate contains an additional dimensional constant $P_n$ and is therefore not sharp. Corollary \ref{sphere_theorem} removes this loss.

\subsection{The whole cluster reciprocal-sum  inequality}

A natural question is whether the preceding dimension-dependent inequality can be extended to
the whole $(m+1)$-term reciprocal sum associated with the coordinate functions of a full minimal immersion into $\mathbb S^m$, namely, does the inequality
\begin{equation}\label{conj}
      \frac{1}{\lambda_1(M,g)}+\cdots+\frac{1}{\lambda_{m+1}(M,g)}\geq\frac{m+1}{n}.
\end{equation}
hold? Such an inequality was first conjectured by Eddaoudi \cite[(1.8)]{Eddaoudi} in terms of conformal volumes. Corollary \ref{sphere_theorem} confirms the inequality on the standard spheres. We next prove the inequality for the Clifford torus $\mathbb{T}^2=\mathbb{R}^2/(2\pi\mathbb{Z})^2$, endowed with the natural flat metric $g_0$, whose natural embedding
\begin{equation*}
      u(x,y)=\frac{1}{\sqrt{2}}(\cos x,\sin x,\cos y,\sin y):\mathbb{T}^2\to\mathbb{S}^3
\end{equation*}
spans the first eigenspace of $g_0$. 

\begin{theorem}\label{thm_torus}
      Let $g$ be a metric on $\mathbb{T}^2=\mathbb{R}^2/(2\pi\mathbb{Z})^2$ which is conformal to $g_0$ with the same area, then
      \begin{equation*}
            \frac{1}{\lambda_1(\mathbb{T}^2,g)}+\cdots+\frac{1}{\lambda_4(\mathbb{T}^2,g)}\geq 4,
      \end{equation*}
      and the equality holds if and only if $g=g_0$.
\end{theorem}

The problem is reduced to controlling the energy matrix $\bm{K}(a)$ associated with the M\"{o}bius deformation $\Phi_a\circ u$. The main difficulty is that a trace estimate is no longer sufficient: one needs the full matrix comparison
\begin{equation*}
      \bm{K}(a)\preccurlyeq\bm{K}(0)=\pi^2\bm{I},\quad a\in\mathbb{B}^4
\end{equation*}
The $\text{SO}(2)\times\text{SO}(2)$ symmetry simplifies the matrix to a small number of nontrivial entries, and the remaining estimates follow from explicit integral identities.

However, this phenomenon does not extend to arbitrary minimal immersions. We construct a counterexample on the Klein bottle, thereby showing that the proposed full-cluster inequality \eqref{conj} fails in general.

\begin{theorem}\label{counter_example}
    There exists a Riemannian metric $g_0$ on the Klein bottle $\mathbb{K}$, admitting a full minimal immersion to $\mathbb{S}^4$ by its first eigenfunctions, and a metric $g$ conformal to $g_0$ with the same volume such that
    \begin{equation*}
        \frac{1}{\lambda_1(\mathbb{K},g)}+\cdots+\frac{1}{\lambda_5(\mathbb{K},g)}<\frac{5}{2}.
    \end{equation*} 
\end{theorem}
The counterexample is obtained by constructing a volume-preserving conformal perturbation of $g_0$ along which the reciprocal sum has negative one-sided first variation. It also identifies a structural obstruction to the unweighted inequality: the mass matrix of the
first eigenfunctions need not be a scalar multiple of the identity. This observation motivates a weighted reciprocal sum, with weights given by the eigenvalues of the mass matrix. We show that this weighted quantity restores conformal criticality at the reference metric and
establish a corresponding conditional lower bound for closed surfaces.

\subsection{Organization} Section \ref{sec:prelim} collects the balancing lemma, the Ritz principle, and the geometric estimate for the volume-Willmore energy. Section \ref{proof_main} proves Theorem \ref{main_theorem} and Corollary \ref{sphere_theorem}. Section \ref{proof_torus} is devoted to the Clifford torus and the proof of Theorem \ref{thm_torus}. Finally, Section \ref{discussion} proves Theorem \ref{counter_example} and discusses the weighted reciprocal sum suggested by the counterexample. Computations of the matrix elements in Section \ref{proof_torus} are collected in the appendix.

\section{Preliminaries}\label{sec:prelim}

\subsection{Balancing and the trace-Ritz principle}

The following lemma is a key ingredient in the proof of Theorem \ref{main_theorem}, which was first introduced by Hersch \cite{Hersch}, and generalized by Laugesen \cite{Laugesen} with modern language.
\begin{lemma}\label{prop:balancing}
      For any finite continuous positive Radon measure $\mu$ on $\mathbb{S}^n,n\geq 2$, there exists a M\"{o}bius transformation $\Phi$ of $\mathbb{S}^n$ such that
      \begin{equation*}
            \int_{\mathbb{S}^n}\Phi d\mu=0\in\R^{n+1}.
      \end{equation*}
\end{lemma}
A convenient parametrization of M\"{o}bius transformations is given by a vector $a\in\mathbb{B}^{n+1}$, and
\begin{equation*}
      \Phi_a(x)=\frac{1-|a|^2}{|x+a|^2}(x+a)+a.
\end{equation*}
This is a conformal transformation of the standard sphere $\mathbb{S}^n$. Motivated by the preceding balancing lemma, we make the following definition.
\begin{definition}
      Let $u=(u_1,\cdots,u_{m+1}):M\to\mathbb{R}^{m+1},m\geq 2$ be a smooth vector-valued map. We say a metric $g$ on $M$ is $u$-balanced if 
      \begin{equation*}
            \int_Mu_idv_g=0\quad\text{for all}\quad1\leq i\leq m+1.
      \end{equation*}
\end{definition}
Under this balancing condition, the following trace-Ritz principle applies.

\begin{lemma}\label{lem:Ritz}
Let $M$ be a closed manifold. Suppose $u_1,\cdots,u_{m+1}\in H^1(M)$ are linearly independent. Set
\begin{equation*}
      \textbf{M}_{ij}=\int_Mu_iu_jdv_g,\qquad
      \bm{K}_{ij}=\int_M\langle du_i,du_j\rangle_gdv_g.
\end{equation*}
If $g$ is a metric on $M$ which is $u$-balanced, then $\bm{M},\bm{K}$ are positive definite and
\begin{equation}\label{eq:Ritz}
 \sum_{i=1}^{m+1}\frac1{\lambda_i(g)}\geq\tr(\bm{K}^{-1}\bm{M}).
\end{equation}
\end{lemma}

\begin{proof}
The matrix $\bm{M}$ is positive definite by linear independence.  A vector in
the trial space with zero Dirichlet energy is constant, and its zero mean
then forces it to vanish, so $\bm{K}$ is positive definite as well.  Let
$0<a_1\leq\cdots\leq a_{m+1}$ be the generalized eigenvalues of the pair
$(\bm{K},\bm{M})$, equivalently the Ritz values of the Laplacian on the trial space. The min--max principle gives
\begin{equation}\label{eq:lambda_ia_i}
     \lambda_i(g)\leq a_i,\quad 1\leq i\leq m+1. 
\end{equation}
The eigenvalues of the reciprocal Ritz matrix $\bm{R}:=\bm{K}^{-1/2}\bm{M}\bm{K}^{-1/2}$ are
$a_1^{-1},\cdots,a_{m+1}^{-1}$.  Therefore
\[
 \sum_{i=1}^{m+1}\frac1{\lambda_i(g)}
 \ge\sum_{i=1}^{m+1}\frac1{a_i}
 =\tr(\bm{K}^{-1}\bm{M}).
\]
\end{proof}
In the following, we refer to $\bm{M}$ and $\bm{K}$ as the mass matrix and the energy matrix associated with $u$ and $g$, respectively.

\subsection{The volume-Willmore energy}

Let $\varphi:M\to\mathbb{S}^m$ be an isometric immersion. We define  the volume-Willmore energy of $\varphi$ to be 
\begin{equation*}
      \mathcal{W}(\varphi):=\int_M(1+|H|^2)dv_{\varphi^*g_{\mathbb{S}^m}},
\end{equation*}
where $H$ represents the mean curvature vector of $\varphi$. For an isometric minimal immersion $u$, we shall show the monotonicity of $\mathcal{W}$ along the M\"{o}bius orbit. For convenience, set
\begin{equation*}
      \rho_a=\frac{1-|a|^2}{|u+a|^2},\quad g_a=(\Phi_a\circ u)^*g_{\mathbb{S}^{m}}=\rho_a^2g_0,
\end{equation*}
and denote by $H_a$ the mean curvature vector of $\Phi_a\circ u$.

Let $a=tv$ where $v\in\mathbb{S}^m$ and $0\leq t<1$.
\begin{lemma}\label{decomp_immersion}
      For any isometric minimal immersion $u:(M,g_0)\to\mathbb{S}^m$ we define a function $f$ on $M$ by $f(p)=\langle v,u(p)\rangle$. Then
      \begin{equation*}
            |H_{tv}|^2=\frac{4t^2}{(1-t^2)^2}(1-f^2-|df|_{g_0}^2).
      \end{equation*}
\end{lemma}
\begin{proof}
      Since $g_a$ is conformal to $g_0$, the conformal transformation formula of the mean curvature vector in \cite{MondinoNguyen} gives
      \begin{equation*}
            |H_a|^2=\frac{1}{\rho_a^2}\left|\left(\left(\nabla^{\mathbb{S}^m}\log\frac{1-|a|^2}{|x+a|^2}\right)\circ u\right)^{\perp}\right|^2.
      \end{equation*}
      A direct computation yields 
      \begin{equation*}
            \nabla^{\mathbb{S}^m}\log\frac{1-|a|^2}{|x+a|^2}=-\frac{2t}{|x+tv|^2}(v-\langle x,v\rangle x).
      \end{equation*}
      As a field, we can orthogonally decompose $v$ into three components at each point of $u(M)$: the normal direction of $\mathbb{S}^m\hookrightarrow\mathbb{R}^{m+1}$, the tangent space of $u(M)$ and the normal space of $u(M)$, which gives $v=\langle v,u\rangle u+v^\parallel+v^\perp$ and $|v^\parallel|^2=|df|^2_{g_0}$. This leads 
      \begin{equation*}
            |(v-\langle u,v\rangle u)^{\perp}|^2=|v^{\perp}|^2=1-f^2-|df|^2_{g_0}.
      \end{equation*}
      and consequently 
      \begin{equation*}
            |H_{tv}|^2=\frac{4t^2|v^{\perp}|^2}{|u+tv|^4\rho_{tv}^2}=\frac{4t^2}{(1-t^2)^2}|v^{\perp}|^2=\frac{4t^2}{(1-t^2)^2}(1-f^2-|df|_{g_0}^2),
      \end{equation*}
      as desired.
\end{proof}

\begin{proposition}\label{monotonicity_Willmore}
      Let $u:(M,g_0)\to\mathbb{S}^m$ be an isometric minimal immersion. Then the function $a\mapsto\mathcal{W}(\Phi_a\circ u)$ is radially non-increasing. In particular, for any $a\in\mathbb{B}^{m+1}$,
      \begin{equation*}
            \mathcal{W}(\Phi_a\circ u)\leq\mathcal{W}(u)=\text{\rm Vol}(M,g_0).
      \end{equation*}
\end{proposition}
\begin{proof}
      It suffices to prove
      \begin{equation}\label{diff_willmore}
            \frac{d}{dt}\mathcal{W}(\Phi_{tv}\circ u)=-\frac{4(n-2)t(1+t^2)}{(1-t^2)^3}\int_{M}|v^{\perp}|^2dv_{g_{tv}}.
      \end{equation} 
      By definition and Lemma \ref{decomp_immersion}, 
      \begin{equation*}
            \mathcal{W}(\Phi_a\circ u)=\text{Vol}(M,g_{tv})+\frac{4t^2}{(1-t^2)^2}\int_M|v^\perp|^2dv_{g_{tv}}.
      \end{equation*}

      On the one hand, using $1=f^2+|df|^2_{g_0}+|v^{\perp}|^2$,
      \begin{equation*}
            \begin{split}
                  \frac{d}{dt}\text{Vol}(M,g_{tv})&=-\frac{2n}{1-t^2}\int_M\frac{2t+(1+t^2)f}{|u+tv|^2}\rho_{tv}^ndv_{g_0}\\
                  &=-\frac{2n}{1-t^2}\int_M\frac{2t(f^2+|df|^2_{g_0}+|v^{\perp}|^2)+(1+t^2)f}{|u+tv|^2}\rho_{tv}^ndv_{g_0}\\
                  &=-\frac{2n}{1-t^2}\int_M\frac{2t|df|^2_{g_0}+2t|v^{\perp}|^2+(1+2tf+t^2)f}{|u+tv|^2}\rho_{tv}^ndv_{g_0}\\
                  &=-\frac{2n}{1-t^2}\int_M\left(\frac{2t|df|^2_{g_0}+2t|v^{\perp}|^2}{|u+tv|^2}+f\right)\rho_{tv}^ndv_{g_0}.\\
            \end{split}
      \end{equation*}
      Since $M$ is closed, 
      \begin{equation*}
            0=-\int_{M}\text{div}(\rho_{tv}^n\nabla f)dv_{g_0}=n\int_Mf\rho_{tv}^ndv_{g_0}+2nt\int_M\frac{|df|^2_{g_0}}{|u+tv|^2}\rho_{tv}^ndv_{g_0}.
      \end{equation*}
      Consequently, 
      \begin{equation*}
            \begin{split}
                \frac{d}{dt}\text{Vol}(M,g_{tv})&=-\frac{4nt}{1-t^2}\int_M\frac{|v^{\perp}|^2}{|u+tv|^2}\rho_{tv}^ndv_{g_0}\\
                &=-\frac{4nt}{(1-t^2)^2}\int_M|v^{\perp}|^2\rho_{tv}^{n+1}dv_{g_0}.
            \end{split}
      \end{equation*}
      On the other hand,
      \begin{equation*}
            \begin{split}
                  \frac{d}{dt}\int_M|v^\perp|^2dv_{g_{tv}}&=-2n\int_M\frac{2t+(1+t^2)f}{(1-t^2)|u+tv|^2}|v^\perp|^2\rho_{tv}^ndv_{g_0}\\
                  &=-\frac{n}{t}\int_M\left(\frac{1+t^2}{1-t^2}-\rho_{tv}\right)|v^\perp|^2\rho_{tv}^ndv_{g_0}\\
                  &=-\frac{n(1+t^2)}{t(1-t^2)}\int_M|v^\perp|^2\rho_{tv}^ndv_{g_0}+\frac{n}{t}\int_M|v^\perp|^2\rho_{tv}^{n+1}dv_{g_0}.\\
            \end{split}
      \end{equation*}
      Combining the two derivative formulas, the term involving $\int_M|v^\perp|^2\rho_{tv}^{n+1}dv_{g_0}$ cancels since
      \begin{equation*}
            -\frac{4nt}{(1-t^2)^2}+\frac{4t^2}{(1-t^2)^2}\cdot\frac{n}{t}=0,
      \end{equation*}
      while the coefficient of $\int_M|v^\perp|^2\rho_{tv}^ndv_{g_0}$ is
      \begin{equation*}
            -\frac{4t^2}{(1-t^2)^2}\cdot\frac{n(1+t^2)}{t(1-t^2)}+\frac{d}{dt}\frac{4t^2}{(1-t^2)^2}=-\frac{4(n-2)t(1+t^2)}{(1-t^2)^3},
      \end{equation*}
      as claimed.
\end{proof}

We next use the volume-Willmore energy to obtain a directional estimate for the energy of an immersion.

\begin{lemma}\label{Dirichlet-Willmore}
      Let $\varphi:(M,h)\to\mathbb{S}^m$ be an isometric immersion, then for any $w\in\mathbb{S}^m$,
      \begin{equation*}
            \int_M|d\langle\varphi,w\rangle|^2_hdv_h\leq\frac{n}{n+1}\mathcal{W}(\varphi).
      \end{equation*}
\end{lemma}
\begin{proof}
      Let $f=\langle\varphi,w\rangle$. Using the formula $\Delta_{h}\varphi=n\varphi-nH$, we know
      \begin{equation*}
            \Delta_hf=nf-n\langle H,w^{\perp}\rangle.
      \end{equation*}
      Multiplying by $f$ and integrating by parts,
      \begin{equation*}
            \int_M|df|^2_hdv_h=n\int_Mf^2dv_h-n\int_Mf\langle H,w^{\perp}\rangle dv_h.
      \end{equation*}
      Since $\varphi$ is isometric and $|w|=1$, we have $1=f^2+|df|^2_{h}+|w^{\perp}|^2$, so
      \begin{equation*}
            \begin{split}
                  &n\mathcal{W}(\varphi)-(n+1)\int_M|df|^2_hdv_h\\
                  =\ &n\int_M(f^2+|df|^2_{h}+|w^{\perp}|^2+|H|^2)dv_h
                  -(n+1)\int_M|df|^2_hdv_h\\
                  =\ &n\int_M(f^2+|w^{\perp}|^2+|H|^2)dv_h-\int_M|df|^2_hdv_h\\
                  =\ &n\int_M(|w^{\perp}|^2+|H|^2+f\langle H,w^{\perp}\rangle)dv_h\geq 0,\\
            \end{split}
      \end{equation*}
      where the last inequality follows from 
      \begin{equation*}
            |w^{\perp}|^2+|H|^2+f\langle H,w^{\perp}\rangle\geq|w^{\perp}|^2+|H|^2-|H||w^{\perp}|\geq 0.
      \end{equation*}
\end{proof}

\section{Sharp reciprocal sums on minimal submanifolds}\label{proof_main}

Let $M$ be an $n$-dimensional closed manifold, $n\geq 2$ and $u:(M,g_0)\to\mathbb{S}^m$ be a \emph{full} isometric minimal immersion. Suppose $g$ is a metric on $M$ which is conformal to $g_0$ with the same volume. Apply Lemma \ref{prop:balancing} to the push-forward measure $u_*(dv_g)$, we can choose a $\Phi_a$ such that $g$ is $\Phi_a\circ u$-balanced. Since $\Phi_a$ is conformal, we can write
\begin{equation*}
      g=\rho^{2/n} g_a=\rho^{2/n}(\Phi_a\circ u)^*g_{\mathbb{S}^m},\quad \rho\in C^{\infty}(M).
\end{equation*}
Define two $(m+1)\times(m+1)$ matrices
\begin{equation*}
      \bm{M}_{ij}=\int_M\Psi_i\Psi_jdv_g,\quad \bm{K}_{ij}=\int_M\langle d\Psi_i,d\Psi_j\rangle_g dv_g,
\end{equation*}
where $\Psi_i=(\Phi_a\circ u)_i$. We also write  $\Psi=(\Psi_1,\cdots,\Psi_{m+1})$.

\subsection{Estimates of matrices}

Using the concavity of $t\mapsto t^{(n-2)/n},t>0$, we have
\begin{equation*}
      t^{(n-2)/n}\leq\frac{n-2}{n}t+\frac{2}{n},\quad t\geq0.
\end{equation*}
This implies
\begin{equation*}
      \begin{split}
           \bm{K}&=\int_M\rho^{(n-2)/n}\langle d\Psi,d\Psi^T\rangle_{g_a}dv_{g_a}\\
           &\preccurlyeq\frac{n-2}{n}\int_M\rho\langle d\Psi,d\Psi^T\rangle_{g_a}dv_{g_a}+\frac{2}{n}\int_M\langle d\Psi,d\Psi^T\rangle_{g_a}dv_{g_a}. \\
      \end{split}
\end{equation*}
We introduce
\begin{equation*}
      \bm{A}_{ij}=\bm{M}_{ij}+\int_M\rho\langle d\Psi_i,d\Psi_j\rangle_{g_a}dv_{g_a},\quad\bm{B}_{ij}=\int_M\langle d\Psi_i,d\Psi_j\rangle_{g_a}dv_{g_a}
\end{equation*}
and denote
\[\bm{C}=\frac{n-2}{n}\bm{A}+\frac{2}{n}\bm{B}.\]
Then we obtain
\begin{equation}\label{KMC}
      \bm{K}+\frac{n-2}{n}\bm{M}\preccurlyeq\bm{C}.
\end{equation}

The following two estimates are useful. 
\begin{lemma}
      Let $d=\frac{n-2}{n}+\frac{2}{n+1}$, then
      \begin{equation*}
           \bm{C}\preccurlyeq d\text{\rm Vol}(M,g_0)\bm{I},\quad \text{\rm tr}(\bm{C})\leq(n+1)d\text{\rm Vol}(M,g_0).
      \end{equation*}
\end{lemma}
\begin{proof}
      We estimate $\bm{A},\bm{B}$ separately. For any $x\in M$, 
      \begin{equation*}
          P(x):=\Psi(x)\Psi(x)^T+\langle d\Psi,d\Psi^T\rangle_{g_a}(x)
      \end{equation*}
      is a linear transformation of $T_{\Psi(x)}\mathbb{R}^{m+1}$. Since $(\Psi_i\Psi_j)(x),\langle d\Psi_i,d\Psi_j\rangle_{g_a}(x)$ give orthogonal projections onto the line $\mathbb{R}\Psi(x)$ and the subspace $d\Psi_x(T_{x}M)$, $P(x)$ is exactly an orthogonal projection of rank $n+1$. After integrating, we have
      \begin{equation*}
            0\preccurlyeq\bm{A}\preccurlyeq\text{Vol}(M,g_0)\bm{I},\quad\text{tr}(\bm{A})=(n+1)\text{Vol}(M,g_0).
      \end{equation*}

      For the matrix $\bm{B}$, applying Lemma \ref{Dirichlet-Willmore} to $\Psi=\Phi_a\circ u$ we have
      \begin{equation*}
            \bm{B}\preccurlyeq\frac{n}{n+1}\mathcal{W}(\Phi_a\circ u)\bm{I}.
      \end{equation*}
      Since $u$ is minimal, Proposition \ref{monotonicity_Willmore} gives
      \begin{equation*}
            \bm{B}\preccurlyeq\frac{n}{n+1}\text{Vol}(M,g_0)\bm{I} 
      \end{equation*}
      and
      \[ 
      \operatorname{tr}(\bm{B}) =\int_M|d\Psi|_{g_a}^2\,dv_{g_a} =n\operatorname{Vol}(M,g_a) \leq n\mathcal{W}(\Psi) \leq  n\operatorname{Vol}(M,g_0). 
      \]
      This proves the lemma.
\end{proof}

\subsection{Proof of Theorem \ref{main_theorem} and Corollary \ref{sphere_theorem}}

Let $b_1\geq\cdots\geq b_{m+1}>0$ be the eigenvalues of 
\begin{equation*}
      \left(\bm{K}+\frac{n-2}{n}\bm{M}\right)^{-1/2}\bm{M}\left(\bm{K}+\frac{n-2}{n}\bm{M}\right)^{-1/2}.
\end{equation*}
Set $f(x)=\frac{x}{1+\frac{n-2}{n}x}$, which is increasing and concave for $x\geq 0$. Then in terms of $a_i$, the generalized eigenvalues of the pair
$(\bm{K},\bm{M})$, we have
\begin{equation*}
            \sum_{i=1}^{n+1}b_i=\sum_{i=1}^{n+1}\frac{1}{a_i+\frac{n-2}{n}}=\sum_{i=1}^{n+1}f\left(\frac{1}{a_i}\right)\leq(n+1)f\left(\frac{1}{n+1}\sum_{i=1}^{n+1}\frac{1}{a_i}\right).
\end{equation*}
Additionally, let $c_1\geq\cdots\geq c_{m+1}>0$ be the eigenvalues of $\bm{C}^{-1/2}\bm{M}\bm{C}^{-1/2}$, and $\bm{P}_i$ be the rank one orthogonal projection to the eigenspace of $c_i$, then
\begin{equation*}
      \bm{C}^{-1/2}\bm{M}\bm{C}^{-1/2}\preccurlyeq c_{n+1}\bm{I}+\sum_{i=1}^{n+1}(c_i-c_{n+1})\bm{P}_i.
\end{equation*}
Consequently
\begin{equation*}
      \begin{split}
            \text{tr}(\bm{M})&=\text{tr}(\bm{C}\bm{C}^{-1/2}\bm{M}\bm{C}^{-1/2})\\
            &\leq c_{n+1}\text{tr}(\bm{C})+\sum_{i=1}^{n+1}(c_i-c_{n+1})\text{tr}(\bm{CP}_i)\\
            &\leq\left((n+1)c_{n+1}+\sum_{i=1}^{n+1}(c_i-c_{n+1})\right)d\text{Vol}(M,g_0)\\
            &=d\text{Vol}(M,g_0)\sum_{i=1}^{n+1}c_i.\\
      \end{split}
\end{equation*}
Hence
\begin{equation*}
      \begin{split}
           \sum_{i=1}^{n+1}b_i\geq\sum_{i=1}^{n+1}c_i
            \geq\left(\frac{n-2}{n}+\frac{2}{n+1}\right)^{-1}
            =\frac{n+1}{n+\frac{n-2}{n}}=(n+1)f\left(\frac{1}{n}\right).
      \end{split}
\end{equation*}
Since $f$ is increasing, it follows that $\frac{1}{n+1}\sum_{i=1}^{n+1}\frac{1}{a_i}\geq\frac{1}{n}$. Finally, using \eqref{eq:lambda_ia_i},
\begin{equation*}
      \sum_{i=1}^{n+1}\frac{1}{\lambda_i(g)}\geq\sum_{i=1}^{n+1}\frac{1}{a_i}\geq\frac{n+1}{n}.
\end{equation*}
This proves the inequality.

It remains to prove the equality condition. Suppose the equality in \eqref{main_inequality} holds. We first show that  $\lambda_1(g)=n$. For $n\geq 3$, the inequality and the strict concavity of $f$ imply that $a_1=\cdots=a_{n+1}=n$. Hence, the Ritz principle gives $\lambda_i(g)=a_i=n$, and particularly, $\lambda_1(g)=n$.

Now suppose $n=2$. On the one hand, the inequality forces
\begin{equation*}
      2\text{Vol}(M,g_0)=\text{tr}(\bm{C})=2\text{Vol}(M,g_a),
\end{equation*}
so by Proposition \ref{monotonicity_Willmore} we know $H_a\equiv0$. As a consequence, $\Psi:(M,g_a)\to\mathbb{S}^m$ is an isometric minimal immersion, thus $\Delta_{g_a}\Psi=n\Psi$. On the other hand, Ritz principle shows that there is a linear combination $\psi$ of $\Psi_i$ realizing $\lambda_1(g)$, so
\begin{equation*}
      \lambda_1(g)\rho\psi=\rho\Delta_g\psi=\Delta_{g_a}\psi=n\psi.
\end{equation*}
This forces $\rho$ to be a constant, and it must be $1$. Hence $\lambda_1(g)=n$.

Finally, by the rigidity statement for the first eigenvalue's inequality $\lambda_1(g)\leq n$, see \cite{ESI2}: if $u(M)$ is not a sphere, then $g=g_0$ and this finishes the proof of Theorem \ref{main_theorem}; if $(M,g_0)$ is the standard sphere, then $g$ is isometric to $g_0$ and this finishes the proof of Corollary \ref{sphere_theorem}. 

\section{Reciprocal sums on the Clifford torus}\label{proof_torus}

In this section, we prove Theorem \ref{thm_torus}. Consider the embedding
\begin{equation*}
      u(x,y):=\frac{1}{\sqrt{2}}(\cos x,\sin x,\cos y,\sin y):\mathbb{T}^2\to\mathbb{S}^3,
\end{equation*}
whose coordinate functions span the eigenspace associated to $\lambda_1(g_0)=1$. Applying Lemma \ref{prop:balancing}, there exists a point $a\in\mathbb{B}^4$ such that $g$ is $\Phi_a\circ u$-balanced. Then the Ritz principle \eqref{eq:Ritz} implies
\begin{equation*}
      \sum_{i=1}^4\frac{1}{\lambda_i(g)}\geq\text{tr}(\bm{K}^{-1}\bm{M}),
\end{equation*}
where
\begin{align*}
      \bm{M}_{ij}&=\int_{\mathbb{T}^2}(\Phi_a\circ u)_i(\Phi_a\circ u)_jdv_g,\\
      \bm{K}_{ij}&=\int_{\mathbb{T}^2}\langle d(\Phi_a\circ u)_i,d(\Phi_a\circ u)_j\rangle dxdy.
\end{align*}
The following estimate for $\bm{K}$ is the key ingredient.
\begin{proposition}\label{prop_estimate_K}
      For any $\xi\in\mathbb{R}^{4}$ and $a\in\mathbb{B}^4$,
      \begin{equation}\label{equ_estimate_K}
            \int_{\mathbb{T}^2}|d\langle\xi,\Phi_a\circ u\rangle|^2dxdy\leq\pi^2|\xi|^2.
      \end{equation}
      Equivalently, $\bm{K}\preccurlyeq\pi^2\bm I$, and $\bm{K}=\pi^2\bm I$   if and only if $a=0$.
\end{proposition}

\begin{proof}[Proof of Theorem \ref{thm_torus}]
      By Proposition \ref{prop_estimate_K}, $\bm{K}\preccurlyeq\pi^2\bm{I}$, hence
      \begin{equation*}
            \sum_{i=1}^4\frac{1}{\lambda_i(g)}\geq\text{tr}(\bm{K}^{-1}\bm{M})\geq\frac{1}{\pi^2}\text{tr}(\bm{M})=4.
      \end{equation*}
      Equality is attained when $g=g_0$. Conversely, suppose $g=\rho g_0$. If the equality holds, then $\bm{K}=\pi^2\bm I$ since $\bm{M}$ is positive definite, thus $a=0$. By Ritz principle, there is a linear combination $\psi$ of $u_i$ realizing $\lambda_1(g)$, so
      \begin{equation*}
            \lambda_1(g)\rho\psi=\rho\Delta_g\psi=\Delta_{g_0}\psi=\psi.
      \end{equation*}
      This forces $\rho\equiv 1$, and hence $g=g_0$.
\end{proof}

The rest of this section is devoted to the proof of Proposition \ref{prop_estimate_K}. As a remark, the method in \cite{LiYau} gives $\text{tr}(\bm{K})\leq4\pi^2$, which is sufficient to get $\lambda_1\leq 1$. However, analyzing entries of $\bm{K}$ can be complicated, so we divide the proof into several steps.

\subsection{Reduction of the energy matrix}
We first compute and reduce the integral in \eqref{equ_estimate_K}. First, one can assume $a=(s,0,t,0),s,t\geq 0$. Indeed, if $Q\in\text{SO}(2)\times\text{SO}(2)\subset\text{SO}(4)$ is a rotation that maps $a=(a_1,a_2,a_3,a_4)$ to $(s,0,t,0)$, then
\begin{equation*}
      (Qu)(x,y)=u(x+\theta_1,y+\theta_2)
\end{equation*}
for some $\theta_1,\theta_2$. Consequently
\begin{equation*}
      \begin{split}
           \int_{\mathbb{T}^2}|d\langle\xi,\Phi_a(u)\rangle|^2dxdy&=\int_{\mathbb{T}^2}|d\langle Q\xi,Q\Phi_a(u)\rangle|^2dxdy\\
            &=\int_{\mathbb{T}^2}|d\langle Q\xi,\Phi_{Qa}(Qu)\rangle|^2dxdy\\
            &=\int_{\mathbb{T}^2}|d\langle Q\xi,\Phi_{Qa}(u)\rangle|^2dxdy.
      \end{split}
\end{equation*}

\begin{lemma}\label{zero_entries}
      For $a=(s,0,t,0)$,
      \begin{equation*}
            \bm{K}_{ij}=0\quad\text{if}\ i\neq j\ \text{and}\ \{i,j\}\neq\{1,3\}.
      \end{equation*}
\end{lemma}
The proof is in Appendix \ref{appendix_1}. As a result, we can write
\begin{equation*}
      \int_{\mathbb{T}^2}|d\langle\xi,\Phi_a(u)\rangle|^2dxdy=\bm{K}_{11}\xi_1^2+2\bm{K}_{13}\xi_1\xi_3+\bm{K}_{33}\xi_3^2+\bm{K}_{22}\xi_2^2+\bm{K}_{44}\xi_4^2.
\end{equation*}
In what follows, by interchanging the two circle factors if necessary, we may further assume $s\geq t$, which does not affect our conclusion.  We also use
\begin{equation*}
      \bm{G}=\left(
      \begin{matrix}
            \bm{K}_{11} & \bm{K}_{13}\\
            \bm{K}_{31} & \bm{K}_{33}\\
      \end{matrix}\right).
\end{equation*}
To prove Proposition \ref{prop_estimate_K}, it is sufficient to show 
\begin{lemma}\label{reduced_prop}
      Under the preceding notations and assumptions,
      \begin{equation*}
            \bm{K}_{22}\leq\bm{K}_{44},\quad
            \bm{G}\preccurlyeq\bm{K}_{44}\bm{I},\quad
            \bm{K}_{44}\leq\pi^2.
      \end{equation*}
\end{lemma}
The remainder of this section is devoted to proving this lemma. We will assume $t>0$ for the computations below. The inequalities in Lemma \ref{reduced_prop} can be extended to the boundary case $t=0$ by continuity.

\subsection{Estimates of the nonzero entries}
To compute the coefficients, we introduce
\begin{equation*}
      J_1(s,t)=\int_{\mathbb{T}^2}\frac{dxdy}{|u+a|^2},
      \quad J_2(s,t)=\int_{\mathbb{T}^2}\frac{dxdy}{|u+a|^4}
\end{equation*}
and
\begin{equation*}
      Q=(1+|a|^4)J_2-(1+|a|^2)J_1,\quad W=\sqrt{(1+|a|^4)^2-16s^2t^2}.
\end{equation*}

\begin{lemma}\label{Q}
      The following inequality holds:
      \begin{equation*}
            Q\geq\frac{48s^2t^2J_2}{3(1+|a|^4)+\sqrt{(1-|a|^4)^2+4(s^2-t^2)^2}}.
      \end{equation*}
\end{lemma}
\begin{proof}
      Set 
      \begin{equation*}
            \kappa=\sqrt{\frac{1+|a|^4-4st}{1+|a|^4+4st}}\leq 1,\quad m=1-\kappa^2.
      \end{equation*}
      Using Lemma \ref{J_1J_2_elliptic}, the desired inequality is equivalent to
      \begin{equation*}
            F(\kappa):=\frac{\kappa^2+6\kappa+1}{\kappa(3\kappa^2+2\kappa+3)}E(m)-K(m)\geq 0.
      \end{equation*}
      Using $E'(m)=\frac{E-K}{2m},K'(m)=\frac{E}{2m(1-m)}-\frac{K}{2m}$, we have
      \begin{equation*}
            F'(\kappa)+f(\kappa)F(\kappa)=\frac{3(\kappa-1)^3(\kappa+1)}{\kappa^2(3\kappa^2+2\kappa+3)^2}E(m)\leq 0,
      \end{equation*}
      where 
      %$f(\kappa)=\frac{9\kappa^3+9\kappa^2+11\kappa+3}{(3\kappa^2+2\kappa+3)^2}$
      $f(\kappa)=\frac{3\kappa+1}{3\kappa^2+2\kappa+3}$. Let $g(\kappa)=\exp\left(\int_1^{\kappa}f(\tau)d\tau\right)$, then $(g(\kappa)F(\kappa))'\leq0$. It follows that, for $\kappa\in(0,1]$,
      \begin{equation*}
            g(\kappa)F(\kappa)\geq g(1)F(1)=0.
      \end{equation*}
      Since $g(\kappa)\geq 0$ we know $F(\kappa)\geq 0$. This completes the proof.
\end{proof}

We first prove the first inequality of Lemma \ref{reduced_prop}. By Lemma \ref{K_22K_44}, 
\begin{equation*}
      \bm{K}_{44}-\bm{K}_{22}=\frac{(1-|a|^2)^2(s^2-t^2)}{48s^2t^2}Q.
\end{equation*}
Since $s\geq t$ and $Q\geq 0$ by Lemma \ref{Q}, $\bm{K}_{44}-\bm{K}_{22}\geq 0$.

To prove the second inequality, it suffices to show that both the trace and the determinant of $\bm{K}_{44}\bm{I}-\bm{G}$ are non-negative. For the trace, we refer to Appendix \ref{comp_K} and get
\begin{equation*}
      \text{tr}(\bm{K}_{44}\bm{I}-\bm{G})=2\bm{K}_{44}-(\bm{K}_{11}+\bm{K}_{33})=\frac{(1-|a|^2)^2(3s^2+t^2)}{48s^2t^2}Q\geq 0.
\end{equation*}
For the determinant,
\begin{equation*}
      \begin{split}
      &\det(\bm{K}_{44}\bm{I}-\bm{G})=\frac{1}{4}\left(\text{tr}(\bm{K}_{44}\bm{I}-\bm{G})^2-(\bm{K}_{11}-\bm{K}_{33})^2-4\bm{K}_{13}^2\right)\\
      =&\ \frac{(1-|a|^2)^4(s^2-t^2)}{1152s^2t^4W^2}
      \bigg(\big((1-|a|^4)^2+(s^2-t^2)^2+3|a|^2(s^2-t^2)\big)Q^2 \\
      &+ 12(s^2-t^2)(1+|a|^4)t^2J_2Q-288(s^2-t^2)s^2t^4J_2^2\bigg).
      \end{split}
\end{equation*}
The expression is non-decreasing as a function of $Q\geq 0$. Hence, by Lemma \ref{Q}, which gives $Q\geq\frac{48s^2t^2}{3(1+|a|^4)+W}J_2$, we have
\begin{equation*}
      \det(\bm{K}_{44}\bm{I}-\bm{G})\geq
      \frac{(1-|a|^2)^4(s^2-t^2)J_2^2}{W(3(1+|a|^4)+W)^2}
      \cdot(|a|^2W-(s^2-t^2)(1+|a|^4)).
\end{equation*}
The above bracket is non-negative, since
\begin{equation*}
      |a|^4W^2-(s^2-t^2)^2(1+|a|^4)^2=4s^2t^2(1-|a|^4)^2\geq 0
\end{equation*}
and $s\geq t$.

Finally, we prove the third inequality. Let $r$ be the radial parameter of the $(s,t)$-disk. By Lemma \ref{K_22K_44} and the formulas for the partial derivatives of $J_2$ and $Q$ in Appendix \ref{derivatives_JQ}, we have
\begin{equation*}
      \bm{K}_{44}=\frac{(1-|a|^2)^2}{4}\left(J_2+\frac{Q}{12t^2}\right).
\end{equation*}
Differentiating along the radial direction, we have
\begin{equation*}
      \frac{d\bm{K}_{44}}{dr}=\frac{1-r^2}{2r(1+r^2)W^2}(C_1J_2-C_2Q).
\end{equation*}
where $d=s^2-t^2\geq 0$ and
\begin{align*}
      C_1&=d((1-r^4)^2-d(6r^4+4r^2+6))\leq d(1-r^4)^2,\\
      C_2&=\frac{(1-r^4)^2((1-r^2)^2+3d)+d^2(6r^4+4r^2+6)}{12t^2}\\
            &\geq\frac{(1-r^4)^2((1-r^2)^2+3d)}{12t^2}.
\end{align*}
As a consequence, by Lemma \ref{Q} and $W\leq1-r^4+2d$,
\begin{equation*}
      \begin{split}
           \frac{d\bm{K}_{44}}{dr}&\leq\frac{(1-r^2)(1-r^4)^2}{2r(1+r^2)W^2}\left(dJ_2-\frac{((1-r^2)^2+3d)}{12t^2}Q\right)\\
           &\leq\frac{(1-r^2)(1-r^4)^2J_2}{2r(1+r^2)W^2}\left(d-\frac{(r^2+d)((1-r^2)^2+3d)}{2+r^4+d}\right).\\
      \end{split}
\end{equation*}
Then, using $r^2\geq\frac{d}{1-r^2+d}$ 
\begin{equation*}
      \begin{split}
          (r^2+d)((1-r^2)^2+3d)&\geq\frac{d(1-r^2)^2}{1-r^2+d}+d(1-r^2)^2+3r^2d+3d^2\\
          &=d(2+r^4+d)+\frac{d^2(1-r^2+2d)}{1-r^2+d}\\
          &\geq d(2+r^4+d).
      \end{split}
\end{equation*}
Consequently, $\frac{d\bm{K}_{44}}{dr}\leq 0$, hence $\bm{K}_{44}\leq\pi^2$.

\section{Reciprocal sums in a general setting}\label{discussion}

In this section, we prove Theorem \ref{counter_example}, and further discuss a possible generalization on other manifolds.

\subsection{The minimal Klein bottle}\label{discussion_klein}
We now prove the counterexample by computing the first variation of
\begin{equation*}
     \mathcal{H}(g)=\sum_{i=1}^{m+1}\frac{1}{\lambda_i(g)}.
\end{equation*}
Let $g_t,|t|<\varepsilon$ be an analytic family of metrics on surface $M$ in $[g_0]$ with fixed area and $\left.\frac{d}{dt}\right|_{t=0^+}g_t=\omega g_0$, and $u:(M,g_0)\to\mathbb{S}^m$ is a smooth map by functions in $E$, the eigenspace of $\lambda_1(g_0)$ with dimension $m+1$. According to \cite{EI08}, the function $t\mapsto\lambda_i(g_t)$ admits right and left derivatives at $t=0$, and $\left.\frac{d}{dt}\right|_{t=0^+}\lambda_i(g_t),1\leq i\leq m+1$ coincides with the $i$-th eigenvalue of the quadratic form
\begin{equation*}
    A(v,v)=-\lambda_1(g_0)\int_{M}v^2\omega dv_{g_0}
\end{equation*}
on $E$ equipped with the $L^2(g_0)$ inner product. Hence,
\begin{equation*}
    \left.\frac{d}{dt}\right|_{t=0^+}\mathcal{H}(g_t)=\sum_{i=1}^{m+1}-\frac{1}{\lambda_i^2(g_0)}\cdot\left.\frac{d}{dt}\right|_{t=0^+}\lambda_i(g_t)=-\frac{\text{tr}A}{\lambda_1^2(g_0)}.
\end{equation*}
In particular, if $\{u_i\}$ are orthogonal, we can take
\begin{equation}\label{omega}
      \omega=-\sum_{i=1}^{m+1}\frac{u_i^2}{\|u_i\|^2_{L^2}}+\frac{m+1}{\text{Area}(M,g_0)}.
\end{equation}
Then $\int_{M}\omega dv_{g_0}=0$ and
\begin{equation*}
    \text{tr}A=-\lambda_1(g_0)\sum_{i=1}^{m+1}\int_M\frac{u_i^2}{\|u_i\|^2_{L^2}}\omega dv_{g_0}=\lambda_1(g_0)\int_M\omega^2 dv_{g_0}\geq 0.
\end{equation*} 
The equality holds if and only if $\omega=0$. Consequently, if $\omega\not\equiv 0$, then $\left.\frac{d}{dt}\right|_{t=0^+}\mathcal{H}(g_t)<0$ and hence $g_0$ is not a local minimizer of $\mathcal{H}$.

Jakobson-Nadirashvili-Polterovich \cite{JNP06} constructed an extremal metric on the Klein bottle $\mathbb{K}$ whose first eigenvalue has multiplicity five and whose five first eigenfunctions give a minimal embedding into $\mathbb{S}^4$. They realize the Klein bottle $\mathbb{K}$ as the quotient of $\mathbb{R}^2$ by the group generated by $(x,y)\mapsto (x+\pi,-y),(x,y)\mapsto(x,y+a)$, where $a>0$ is a conformal parameter. Its double cover is the torus $\mathbb{T}$ with fundamental domain in $\mathbb{R}^2$ for the group of motions generated by $(x,y)\mapsto(x + 2\pi,y),(x, y)\mapsto(x, y + a)$. The functions on $\mathbb{K}$ can thus be thought of as functions on $\mathbb{T}$ satisfying the symmetry $f (x, y) = f(x +\pi,-y)$. In their example, $a=2K\left(1/4\right)$ where $K$ is the complete elliptic integral of the first kind with the convention used in appendix, and the metric is (we rescale their metric by a factor $\frac{1}{2}$, so that $\lambda_1(g_0)=2$)
\begin{equation*}
    g_0=\frac{1}{2}(5-2\cos^2\theta)g_{\mathbb{R}^2},
\end{equation*}
where $\theta$ is a function satisfying $(\theta')^2=4-\cos^2\theta,\theta(0)=0$.
Moreover, the first eigenspace has the orthogonal basis
\begin{equation}\label{basis}
    \varphi_0(y),\quad
    \varphi_1(y)\cos x,\quad \varphi_1(y)\sin x,\quad
    \varphi_2(y)\cos2x,\quad \varphi_2(y)\sin2x.
\end{equation}
Here
\begin{equation*}\label{phitheta}
    \varphi_0^2=\frac58\cos^2\theta,
    \qquad
    \varphi_1^2=\frac12\sin^2\theta,
    \qquad
    \varphi_2^2=\frac12-\frac18\cos^2\theta.
\end{equation*}
It is easy to check that the five functions in \eqref{basis} give an isometric minimal immersion to $\mathbb{S}^4$.

\begin{proof}[Proof of Theorem \ref{counter_example}]
      By the preceding discussion, it suffices to prove the factor $\omega$ defined by \eqref{omega} associated to the basis \eqref{basis}, does not vanish identically. We set
      \begin{equation*}
            \alpha(\theta)=\frac{5-2\cos^2\theta}{\sqrt{4-\cos^2\theta}},
            \quad
            I_1=\int_0^{2\pi}\alpha(\theta)\,d\theta,
            \quad
            I_2=\int_0^{2\pi}\cos^2\theta\alpha(\theta)\,d\theta. 
      \end{equation*}
      Then
      \begin{align*}
            \|\varphi_0(y)\|^2_{L^2}&=\frac{5\pi}{16}I_2,\\
             \|\varphi_1(y)\cos x\|^2_{L^2}=\|\varphi_1(y)\sin x\|^2_{L^2}&=\frac{\pi}{8}(I_1-I_2),\\
              \|\varphi_2(y)\cos 2x\|^2_{L^2}=\|\varphi_2(y)\sin 2x\|^2_{L^2}&=\frac{\pi}{32}(4I_1-I_2).
      \end{align*}
      and
      \begin{equation*}
            \omega=-\frac{2\cos^2\theta}{\pi I_2}-\frac{4(1-\cos^2\theta)}{\pi(I_1-I_2)}-\frac{4(4-\cos^2\theta)}{\pi(4I_1-I_2)}+\frac{5}{\mathrm{Area}(\mathbb K,g_0)}=C_0+C_1\cos^2\theta,
      \end{equation*}
      where $C_0$ is a constant and
      \begin{equation*}
            C_1=-\frac{2}{\pi I_1}\cdot\frac{4-15r+5r^2}{r(1-r)(4-r)},\quad r=\frac{I_2}{I_1}.
      \end{equation*}
      We claim that $C_1>0$, which implies $\omega$ is not a constant. Indeed, using $\cos^2\theta\in[0,1]$ we have $\sqrt3\leq\alpha\leq\frac52$ and
      \begin{equation*}
            1>r=\frac{I_2}{I_1}
            \geq\frac{\displaystyle\sqrt3\int_0^{2\pi}\cos^2\theta\,d\theta}
            {\displaystyle\frac{5}{2}\int_0^{2\pi}d\theta}
            =\frac{\sqrt3}{5}.
      \end{equation*}
      This implies that $4-15r+5r^2<0$ and $r(1-r)(4-r)>0$. Consequently, $\omega\neq 0$. Finally, taking $g=(1+t\omega)g_0$ for sufficiently small $t>0$ finishes the proof.
\end{proof}

\subsection{A weighted reciprocal sum}

The trace-Ritz method developed before, together with the preceding counterexample, suggests that we consider the following weighted reciprocal sum:
\begin{equation*}
      \mathcal{H}^{\mu}(g)=\frac{\mu_1}{\lambda_1(M,g)}+\cdots+\frac{\mu_{m+1}}{\lambda_{m+1}(M,g)},
\end{equation*}
where $\mu_1\geq\cdots\mu_{m+1}>0$ are the eigenvalues of the mass matrix
\begin{equation*}
      (\bm{M}_0)_{ij}=\int_{M}u_iu_jdv_{g_0},\quad 1\leq i,j\leq m+1.
\end{equation*}
Then $\mathcal{H}^{\mu}(g_0)=\frac{\text{Area}(M,g_0)}{\lambda_1(M,g_0)}$ since $\text{tr}(\bm{M}_0)=\text{Area}(M,g_0)$. Furthermore, after a rotation one can assume the coordinate functions of $u$ form an orthogonal basis of $E$ and $\bm{M}_0=\text{diag}(\mu_1,\cdots,\mu_{m+1})$. Let $g_t$ be an area-preserving conformal deformation as in Section \ref{discussion_klein} with \eqref{omega}. By von Neumann's trace inequality, we have
\begin{equation*}
      \begin{split}
           \left.\frac{d}{dt}\right|_{t=0^+}\mathcal{H}^{\mu}(g_t)&=\sum_{i=1}^{m+1}-\frac{\mu_i}{\lambda_i^2(g_0)}\cdot\left.\frac{d}{dt}\right|_{t=0^+}\lambda_i(g_t)\\
           &\geq\frac{1}{\lambda_1(g_0)}\int_M\omega\sum_{i=1}^{m+1}\mu_i\frac{u_i^2}{\|u_i\|^2_{L^2}}dv_{g_0}=0.
      \end{split}
\end{equation*}
Similarly, $ \left.\frac{d}{dt}\right|_{t=0^-}\mathcal{H}^{\mu}(g_t)\leq 0$. Thus $g_0$ is a conformally critical point of $\mathcal{H}^{\mu}$. The following proposition provides further justification for introducing these weights.
\begin{proposition}
      Let $M$ be a closed surface and $u:(M,g_0)\to\mathbb{S}^m$ be a full smooth map by first eigenfunctions, then for any $u$-balanced metric $g$ which is conformal to $g_0$ with the same area,
      \begin{equation*}
            \sum_{i=1}^{m+1}\frac{\mu_i}{\lambda_i(g)}\geq\frac{\text{\rm Area}(g_0)}{\lambda_1(g_0)}.
      \end{equation*}
\end{proposition}
\begin{proof}
      We use the notation of Lemma \ref{lem:Ritz}. By $\lambda_i(g)\leq a_i$ and von Neumann's trace inequality,
      \begin{equation*}
            \sum_{i=1}^{m+1}\frac{\mu_i}{\lambda_i(g)}\geq\sum_{i=1}^{m+1}\frac{\mu_i}{a_i}\geq\text{tr}(\bm{M}_0\bm{R}).
      \end{equation*}
      Conformal invariance of Dirichlet energy yields
      \begin{equation*}
            \bm{K}_{ij}=\int_M\langle du_i,du_j\rangle_{g_0}dv_{g_0}=\lambda_1(g_0)(\bm{M}_0)_{ij},
      \end{equation*}
      hence
      \begin{equation*}
            \begin{split}
                  \text{tr}(\bm{M}_0\bm{R})&=\text{tr}(\bm{M}_0\bm{K}^{-1/2}\bm{M}\bm{K}^{-1/2})\\
                  &=\frac{1}{\lambda_1(g_0)}\text{tr}(\bm{M}_0^{1/2}\bm{M}\bm{M}_0^{-1/2})
                  =\frac{1}{\lambda_1(g_0)}\text{tr}(\bm{M})=\frac{\text{Area}(g_0)}{\lambda_1(g_0)}.
            \end{split}
      \end{equation*}
      This completes the proof.
\end{proof}

\appendix

\section{Computation of the matrix entries}\label{appendix}

\subsection{Proof of Lemma \ref{zero_entries}}\label{appendix_1}

Under the above assumption, we directly compute that
\begin{equation*}
      \begin{split}
            |d\langle \xi,\Phi_a(u)\rangle|^2
            =&\ \left|d\left(\frac{1-|a|^2}{|u+a|^2}\langle\xi,u+a\rangle+\langle\xi,a\rangle\right)\right|^2\\
            =&\ (1-|a|^2)^2\cdot\frac{||u+a|^2d\langle\xi,u\rangle-2\langle\xi,u+a\rangle d\langle a,u\rangle|^2}{|u+a|^8}\\
            =&\ \frac{(1-|a|^2)^2}{|u+a|^8}(\langle\xi, X\rangle^2+\langle\xi,Y\rangle^2)
      \end{split}
\end{equation*}
where 
\begin{align*}
      X&=|u+a|^2\partial_xu+\sqrt{2}s\sin x(u+a),\\
      Y&=|u+a|^2\partial_yu+\sqrt{2}t\sin y(u+a).\\
\end{align*}
Then a direct computation gives
\begin{align*}
      X_1&=-\frac{\sin x}{\sqrt{2}}(1-s^2+t^2+\sqrt{2}t\cos y),\\
      X_2&=\frac{\cos x}{\sqrt{2}}(1+s^2+t^2+\sqrt{2}t\cos y)+s,\\
      X_3&=s\sin x(\cos y+\sqrt{2}t),\quad X_4=s\sin x\sin y,\\
\end{align*}
and
\begin{align*}
      Y_1&=t\sin y(\cos x+\sqrt{2}s),\quad Y_2=t\sin x\sin y,\\
      Y_3&=-\frac{\sin y}{\sqrt{2}}(1+s^2-t^2+\sqrt{2}s\cos x),\\
      Y_4&=\frac{\cos y}{\sqrt{2}}(1+s^2+t^2+\sqrt{2}s\cos x)+t.\\
\end{align*}
Hence, by symmetry, for $i\neq j,(i,j)\neq (1,3)$,
\begin{equation*}
      \bm{K}_{ij}=(1-|a|^2)^2\int_{\mathbb{T}^2}\frac{X_iX_j+Y_iY_j}{|u+a|^8}dxdy=0,
\end{equation*}
since it is easy to check that 
\begin{equation*}
      |u+a|^2=1+s^2+t^2+\sqrt{2}s\cos x+\sqrt{2}t\cos y
\end{equation*}
is even about $x,y$, $X_iX_j+Y_iY_j$ is odd about $x$ if $\{i,j\}=\{1,2\},\{2,3\},\{2,4\}$ and $y$ if $\{i,j\}=\{1,4\},\{3,4\}$.

\subsection{Computation of $J_1$ and $J_2$}
\begin{lemma}\label{J_1J_2}
      The two integrals $J_1,J_2$ satisfy
      \begin{align*}
            \partial_s J_1&=-\frac{1}{2s}J_1+\frac{1}{2s}\left(1-|a|^2-\frac{2|a|^2(s^2-t^2)}{1+|a|^2}\right)J_2,\\
            \partial_t J_1&=-\frac{1}{2t}J_1+\frac{1}{2t}\left(1-|a|^2+\frac{2|a|^2(s^2-t^2)}{1+|a|^2}\right)J_2.
      \end{align*}
\end{lemma}
\begin{proof}
      First, direct computation shows
      \begin{equation}\label{partial_J}
            \partial_sJ_1=-\int_{\mathbb{T}^2}\frac{2s+\sqrt{2}\cos x}{|u+a|^4}dxdy,\quad\partial_tJ_1=-\int_{\mathbb{T}^2}\frac{2t+\sqrt{2}\cos y}{|u+a|^4}dxdy.
      \end{equation}
      Then
      \begin{equation}\label{J_equ_1}
            \begin{split}
                  s\partial_{s}J_1+t\partial_{t}J_1&=-2(s^2+t^2)J_2-\sqrt{2}\int_{\mathbb{T}^2}\frac{s\cos x+t\cos y}{|u+a|^4}dxdy\\
                  &=-2(s^2+t^2)J_2-\int_{\mathbb{T}^2}\frac{|u+a|^2-(1+s^2+t^2)}{|u+a|^4}dxdy\\
                  &=-J_1+(1-s^2-t^2)J_2.
            \end{split}
      \end{equation}
      On the other hand, 
      \begin{equation*}
            \begin{split}
                  0&=\int_{\mathbb{T}^2}\partial_x\left(\frac{\sin x}{|u+a|^2}\right)dxdy=\int_{\mathbb{T}^2}\left(\frac{\cos x}{|u+a|^2}+\frac{\sqrt{2}s\sin^2 x}{|u+a|^4}\right)dxdy\\
                  &=\int_{\mathbb{T}^2}\frac{(1+s^2+t^2)\cos x+\sqrt{2}s+\sqrt{2}t\cos x\cos y}{|u+a|^4}dxdy
            \end{split}
      \end{equation*}
      which gives
      \begin{equation*}
            (1+s^2+t^2)\int_{\mathbb{T}^2}\frac{\cos x}{|u+a|^4}dxdy=-\sqrt{2}sJ_2-\sqrt{2}t\int_{\mathbb{T}^2}\frac{\cos x\cos y}{|u+a|^4}dxdy.
      \end{equation*}
      Substituting this identity into \eqref{partial_J} and using symmetry, we obtain
      \begin{align*}
            (1+s^2+t^2)\partial_{s}J_1&=-2s(s^2+t^2)J_2+2t\int_{\mathbb{T}^2}\frac{\cos x\cos y}{|u+a|^4}dxdy,\\
            (1+s^2+t^2)\partial_{t}J_1&=-2t(s^2+t^2)J_2+2s\int_{\mathbb{T}^2}\frac{\cos x\cos y}{|u+a|^4}dxdy.
      \end{align*}
      Consequently
      \begin{equation}\label{J_equ_2}
            s\partial_sJ_1-t\partial_tJ_1=-\frac{2(s^2+t^2)(s^2-t^2)}{1+s^2+t^2}J_2.
      \end{equation}
      Finally, combining \eqref{J_equ_1} and \eqref{J_equ_2} gives the conclusion.
\end{proof}

We next express $J_1,J_2$ in terms of elliptic integrals, using the convention
\begin{equation*}
      K(m)=\int_{0}^{\pi/2}\frac{d\theta}{\sqrt{1-m\sin^2\theta}},\quad E(m)=\int_0^{\pi/2}\sqrt{1-m\sin^2\theta}d\theta.
\end{equation*}
\begin{lemma}\label{J_1J_2_elliptic}
      Let $m=\frac{8st}{1+|a|^4+4st}$, then
      \begin{align*}
            J_1&=\frac{8\pi}{\sqrt{1+|a|^4+4st}}K(m),\\
            J_2&=\frac{8\pi(1+|a|^2)}{\sqrt{1+|a|^4+4st}(1+|a|^4-4st)}E(m).
      \end{align*}
\end{lemma}
\begin{proof}
	For parameters $\alpha,\beta,\gamma$ with $\alpha>|\beta|+|\gamma|$,
 consider the   integral
      \begin{equation*}
            \begin{split}
                 J&=\int_{\mathbb{T}^2}\frac{dxdy}{\alpha+\beta\cos x+\gamma\cos y}\\
                 &=2\pi\int_{0}^{2\pi}\frac{dy}{\sqrt{(\alpha+\gamma\cos y)^2-\beta^2}}\\
                 &=\frac{8\pi}{\sqrt{\alpha^2-(\beta-\gamma)^2}}K(m),\quad m=\frac{4\beta\gamma}{\alpha^2-(\beta-\gamma)^2}.
            \end{split}
      \end{equation*}
      Then taking $\alpha=1+s^2+t^2,\beta=\sqrt{2}s,\gamma=\sqrt{2}t$ we get the formula for $J_1$. To compute $J_2$, we differentiate $J$ with respect to $\alpha$, then
      \begin{equation*}
            -\partial_{\alpha}J=\frac{8\pi\alpha}{(\alpha^2-(\beta-\gamma)^2)^{3/2}}(K(m)+2mK'(m)).
      \end{equation*}
      Using the identity $K'(m)=\frac{E(m)}{2m(1-m)}-\frac{K(m)}{2m}$, 
      \begin{equation*}
            -\partial_{\alpha}J=\frac{8\pi\alpha}{(\alpha^2-(\beta-\gamma)^2)^{3/2}}\frac{E(m)}{1-m}.
      \end{equation*}
      Evaluating this expression at $J_2=-\partial_{\alpha}J_1$ by replacing $\alpha=1+s^2+t^2$ yields $J_2$.
\end{proof}

\subsection{Computation of $J_{2,s}$ and $Q_{s}$}\label{derivatives_JQ}

From now on, we set
\begin{equation*}
      P_1=1+|a|^4+4st,\quad P_2=1+|a|^4-4st,\quad W^2=P_1P_2.
\end{equation*}
Differentiating the second formula of Lemma \ref{J_1J_2_elliptic} and using the differentiation formula for $E,K$, we have
\begin{equation*}
      J_{2,s}=\left(\frac{2s}{1+|a|^2}-\frac{2|a|^2s+2t}{P_1}-\frac{4|a|^2s-4t}{P_2}\right)J_2+\frac{8\pi(\partial_sm)(1+|a|^2)}{2mP_2\sqrt{P_1}}(E-K).
\end{equation*}
The second term is
\begin{equation*}
      \frac{8\pi(1+|a|^2)}{P_2\sqrt{P_1}}(E-K)=J_2-\frac{1+|a|^2}{P_2}J_1=\frac{Q-4stJ_2}{P_2}.
\end{equation*}
Consequently,
\begin{equation*}
      J_{2,s}=\frac{2s}{W^2}\left(\frac{W^2}{1+|a|^2}+12t^2-3|a|^2(1+|a|^4)\right)J_2+\frac{1-|a|^4-2|a|^2(s^2-t^2)}{2sW^2}Q.
\end{equation*}

Differentiating the definition of $Q$ and using the above formula of $J_{2,s}$, we have
\begin{equation*}
      \begin{split}
            Q_s&=4|a|^2sJ_2+(1+|a|^4)J_{2,s}-2sJ_1-(1+|a|^2)J_{1,s}\\
            &=(1+|a|^4)J_{2,s}+\frac{2s(3|a|^2+2|a|^4-1)}{1+|a|^2}J_2+\left(\frac{2s}{1+|a|^2}-\frac{1}{2s}\right)Q\\
            &=\frac{24st^2(1-|a|^4-2|a|^2(s^2-t^2))}{W^2}J_2\\
            &\quad+\frac{2s}{W^2}\left(\frac{W^2}{1+|a|^2}+|a|^2(1-|a|^4)-2(s^2-t^2)\right)Q.
      \end{split}
\end{equation*}

\subsection{Computation of $\textbf{\emph{K}}$}\label{comp_K}

We use the following lemma, which enables us to compute all entries of the energy matrix in a unified way.
\begin{lemma}\label{integral_lemma}
Let $R>0$ and $f,g$ be smooth functions on a closed Riemannian manifold $M$. Then
\begin{equation*}
      3\int_M\left\langle d\left(\frac fR\right),d\left(\frac gR\right)\right\rangle dv
      =\int_M\left(\frac{\langle df,dg\rangle+f\Delta g+g\Delta f}{R^2}-\frac{fg\Delta R}{R^3}
      \right)dv.
\end{equation*}
\begin{proof}
      For arbitrary $f,g$ and positive $R$,
\begin{equation*}
      \left\langle d\left(\frac{f}{R}\right),d\left(\frac{g}{R}\right)\right\rangle=\frac{\langle df,dg\rangle}{R^2}-\frac{\langle d(fg),dR\rangle}{R^3}+\frac{fg|dR|^2}{R^4}.
\end{equation*}
The divergence theorem gives
\begin{equation*}
      0=\int_{M}\text{div}\left(\frac{fg}{R^3}\nabla R\right)dv,
\end{equation*}
so
\begin{equation*}
      3\int_{M}\frac{fg|dR|^2}{R^4}dv=\int_{M}\left(\frac{\langle d(fg),dR\rangle}{R^3}-\frac{fg\Delta R}{R^3}\right)dv.
\end{equation*}
Then using
\begin{equation*}
      \int_{M}\frac{\langle d(fg),dR\rangle}{R^3}dv=-\frac{1}{2}\int_{M}\langle d(fg),dR^{-2}\rangle dv=-\frac{1}{2}\int_{M}\frac{\Delta(fg)}{R^2}dv
\end{equation*}
and $\Delta(fg)=f\Delta g+g\Delta f-2\langle df,dg\rangle$, we conclude the desired identity.
\end{proof}

\end{lemma}
\begin{lemma}\label{K_22K_44}
      \begin{align*}
            \bm{K}_{22}&=\frac{(1-|a|^2)^2}{48s^2}((1+|a|^4+12s^2)J_2-(1+|a|^2)J_1),\\
            \bm{K}_{44}&=\frac{(1-|a|^2)^2}{48t^2}((1+|a|^4+12t^2)J_2-(1+|a|^2)J_1).
      \end{align*}
\end{lemma}
\begin{proof}
      By symmetry it suffices to compute $\bm{K}_{22}$. Applying \ref{integral_lemma} with $f=g=\sin x$ and $R=|u+a|^2$ yields
      \begin{equation*}
            \bm{K}_{22}=\frac{(1-|a|^2)^2}{6}\left(J_2+(1+|a|^2)\int_{\mathbb{T}^2}\frac{\sin^2x}{|u+a|^6}dxdy\right).
      \end{equation*}
      Using 
      \begin{equation*}
            0=\int_{\mathbb{T}^2}\partial_x\left(\frac{\sin x}{|u+a|^4}\right)dxdy=\int_{\mathbb{T}^2}\left(\frac{\cos x}{|u+a|^4}+\frac{2\sqrt{2}s\sin^2 x}{|u+a|^6}\right)dxdy
      \end{equation*}
      and the first identity of \eqref{partial_J},
      \begin{equation*}
            \int_{\mathbb{T}^2}\frac{\cos x}{|u+a|^4}=-\frac{1}{\sqrt{2}}(\partial_s J_1+2sJ_2),
      \end{equation*}
      we have
      \begin{equation*}
            \int_{\mathbb{T}^2}\frac{\sin^2 x}{|u+a|^6}=\frac{\partial_s J_1+2sJ_2}{4s}.
      \end{equation*}
      So 
      \begin{equation*}
            \bm{K}_{22}=\frac{(1-|a|^2)^2}{2}\left(\frac{3+|a|^2}{6}J_2+\frac{1+|a|^2}{12s}\partial_sJ_1\right).
      \end{equation*}
      Substituting the formula from Lemma \eqref{J_1J_2} and simplifying completes the proof.
\end{proof}

We now compute $\bm{K}_{11},\bm{K}_{13}$ and $\bm{K}_{33}$. Taking $f=s+\frac{\cos x}{\sqrt{2}},g=t+\frac{\cos y}{\sqrt{2}}$ and $R=|u+a|^2$ in Lemma \eqref{integral_lemma} we have
\begin{align*}
      \frac{3\bm{K}_{11}}{(1-|a|^2)^2}&=\left(\frac{1}{2}-s^2\right)J_2+(1+|a|^2)\int_{\mathbb{T}^2}\frac{f^2}{|u+a|^6}dxdy\\
      \frac{3\bm{K}_{13}}{(1-|a|^2)^2}&=\frac{1}{2}\int_{\mathbb{T}^2}\frac{\cos x\cos y}{|u+a|^4}dxdy-stJ_2+(1+|a|^2)\int_{\mathbb{T}^2}\frac{fg}{|u+a|^6}dxdy.
\end{align*}
Periodically integrating $\partial_x\left(\frac{\sin x}{R}\right)$ and $\partial_y\left(\frac{\sin y}{R}\right)$ gives
\begin{align*}
      0&=(1+|a|^2)\int_{\mathbb{T}^2}\frac{\cos x}{|u+a|^4} dxdy+\sqrt{2}sJ_2+\sqrt{2}t\int_{\mathbb{T}^2}\frac{\cos x\cos y}{|u+a|^4}dxdy,\\
      0&=(1+|a|^2)\int_{\mathbb{T}^2}\frac{\cos y}{|u+a|^4} dxdy+\sqrt{2}tJ_2+\sqrt{2}s\int_{\mathbb{T}^2}\frac{\cos x\cos y}{|u+a|^4}dxdy.
\end{align*}
Multiply the two equations by $\sqrt{2}s$ and $\sqrt{2}t$ and add, since
\begin{equation*}
      \begin{split}
           \int_{\mathbb{T}^2}\frac{\sqrt{2}s\cos x+\sqrt{2}t\cos y}{|u+a|^4}dxdy&=\int_{\mathbb{T}^2}\frac{|u+a|^2-1-|a|^2}{|u+a|^4}dxdy\\
           &=J_1-(1+|a|^2)J_2, \\
      \end{split}
\end{equation*}
we obtain
\begin{equation*}
      4st\int_{\mathbb{T}^2}\frac{\cos x\cos y}{|u+a|^4}dxdy=(1+|a|^2)^2J_2-2|a|^2J_2-(1+|a|^2)J_1=Q.
\end{equation*}
Differentiating $J_1$, we obtain
\begin{align*}
      J_{1,s}&=-2\int_{\mathbb{T}^2}\frac{f}{R^2}dxdy,\\
      J_{1,ss}&=-2J_2+8\int_{\mathbb{T}^2}\frac{f^2}{R^3}dxdy,\\
      J_{1,st}&=8\int_{\mathbb{T}^2}\frac{fg}{R^3}dxdy.
\end{align*}
Then we conclude that
\begin{align*}
      \frac{3\bm{K}_{11}}{(1-|a|^2)^2}&=\left(\frac{1}{2}-s^2\right)J_2+\frac{(1+|a|^2)}{8}(J_{1,ss}+2J_2),\\
      \frac{3\bm{K}_{13}}{(1-|a|^2)^2}&=\frac{Q}{8st}-stJ_2+\frac{1+|a|^2}{8}J_{1,st}.
\end{align*}

Finally, using
\begin{equation*}
      \begin{split}
            J_{1,ss}=&\ \frac{Q_s}{2s(1+|a|^2)}-\left(\frac{1}{2s^2(1+|a|^2)}+\frac{1}{(1+|a|^2)^2}\right)Q\\
            &-\left(\frac{2|a|^2}{1+|a|^2}+\frac{4s^2}{(1+|a|^2)^2}\right)J_2-\frac{2|a|^2s}{1+|a|^2}J_{2,s},
      \end{split}
\end{equation*}
we have
\begin{equation*}
      \begin{split}
           \bm{K}_{11}=(1-|a|^2)^2&\left(\left(\frac{1}{4}-\frac{(s^2-t^2)(1-|a|^4+2(s^2-t^2)^2)}{2W^2}\right)J_2\right.\\
            &\left.-\left(\frac{1}{48s^2}+\frac{(s^2-t^2)(1-|a|^4)}{12W^2}\right)Q\right).
      \end{split}
\end{equation*}
Interchanging $s,t$ yields $\bm{K}_{33}$, and consequently
\begin{equation*}
      \begin{split}
           \bm{K}_{11}-\bm{K}_{33}=(1-|a|^2)^2(s^2-t^2)&\left(-\frac{1-|a|^4+2(s^2-t^2)^2}{W^2}J_2\right.\\
            &\left.+\left(\frac{1}{48s^2t^2}-\frac{1-|a|^4}{6W^2}\right)Q\right).
      \end{split}
\end{equation*}

It remains to compute $\bm{K}_{13}$. Using 
\begin{equation*}
      J_{1,st}=\frac{Q_{t}}{2s(1+|a|^2)}-\frac{tQ}{s(1+|a|^2)^2}-\frac{2|a|^2s}{1+|a|^2}J_{2,t}-\frac{4st}{(1+|a|^2)^2}J_2
\end{equation*}
together with the formulas for $Q_t$ and $J_{2,t}$ in Appendix \ref{derivatives_JQ}, we have 
\begin{equation*}
      \frac{3\bm{K}_{13}}{(1-|a|^2)^2}=\frac{1}{8st}\left(1-\frac{(1+|a|^4)(s^2-t^2)^2}{W^2}\right)Q-\frac{6st(s^2-t^2)^2}{W^2}J_2.
\end{equation*}

\section*{Declaration on the Use of Artificial Intelligence}

During the preparation of this manuscript, the authors used ChatGPT for language polishing and grammar checking. ChatGPT was also used to assist with the integral computations in the appendix. The authors independently verified and edited all AI-assisted content, and take full responsibility for the content of the manuscript.

\end{document}